\documentclass[11pt,reqno]{amsart}
\usepackage[T1]{fontenc}
\usepackage{lmodern,amsmath,amssymb,booktabs,array,tabularx,tikz,float,hyperref,comment}
\usepackage[margin=1.15in]{geometry}

\hypersetup{hidelinks}
\usetikzlibrary{positioning,calc}
\newtheorem{theorem}{Theorem}[section]
\newtheorem{lemma}[theorem]{Lemma}
\newtheorem{proposition}[theorem]{Proposition}
\newtheorem{corollary}[theorem]{Corollary}
\theoremstyle{definition}
\newtheorem{example}{Example}[section]
\newcommand{\A}{\mathcal A}
\newcommand{\B}{\mathcal B}
\newcommand{\supp}{\operatorname{supp}}

\newcommand{\floor}[1]{\left\lfloor #1\right\rfloor}
\newcommand{\ceil}[1]{\left\lceil #1\right\rceil}
\newcommand{\avoid}{\not\to}
\tikzset{v/.style={circle,fill=black,inner sep=2pt},missing/.style={red!75!black,dashed,thick},rededge/.style={red!75!black,very thick},blueedge/.style={blue!75!black,very thick}}
\title[Destroying the Ramsey property]{Destroying the Ramsey Property:\\ Stars, Cliques, and Parity}
\author{Richard M. Low}
\address{Department of Mathematics and Statistics, San Jose State University, San Jose, CA 95192, USA}
\email{richard.low@sjsu.edu}
\subjclass[2020]{05C55, 05C15, 05C35, 05D10}
\keywords{Ramsey numbers, edge deletion, star-critical Ramsey numbers, stars, matchings, critical graphs}
\begin{document}
\begin{abstract}
How many edges must be removed from a complete graph at its Ramsey threshold to destroy the Ramsey property? For multicolor problems involving stars and complete graphs, we determine this number and characterize every optimal deletion pattern. The answer is governed by the parity of the star sizes and is unchanged by adjoining complete graph targets in new colors. We also identify when one deletion suffices but the classical vertex-duplication argument fails.
\end{abstract}
\maketitle

\section{Introduction: from Cowen's theorem to stars}
A Ramsey problem asks how large a complete graph must be before every coloring of its edges contains a prescribed monochromatic graph. More precisely, given graphs $G_1,\ldots,G_r$, the Ramsey number $R(G_1,\ldots,G_r)$ is the least integer $n$ such that every coloring of the edges of $K_n$ with colors $1,\ldots,r$ contains a copy of $G_i$ in color $i$ for some $i$. We write $H\to(G_1,\ldots,G_r)$ if a host graph $H$ has this property and $H\avoid(G_1,\ldots,G_r)$ otherwise. A coloring witnessing the latter is called an \emph{avoiding coloring}. All graphs are finite and simple unless otherwise indicated, copies need not be induced, colors need not all be used, and every target has at least one edge. An avoiding coloring of $K_{n-1}$, where $n$ is the Ramsey number, is called a critical coloring.

\subsection{Why deleting one edge can be enough}
Cowen \cite{cowen} proved that if $n=R(K_s,K_t)$, then $K_n-e\avoid(K_s,K_t)$. Low, Kapbasov, Kapbasov and Bereg \cite[Theorem 3]{low} extended this result to any number of complete graph targets. Their argument, which also proves Cowen's result, is strikingly simple. Start with a critical coloring of $K_{n-1}$, choose a vertex $v$, and add a new vertex $v'$ with exactly the same colored connections to all the other vertices. Leave the edge $vv'$ absent. Any complete graph in the new host uses at most one of $v,v'$, so a forbidden clique would already have existed in the original coloring.

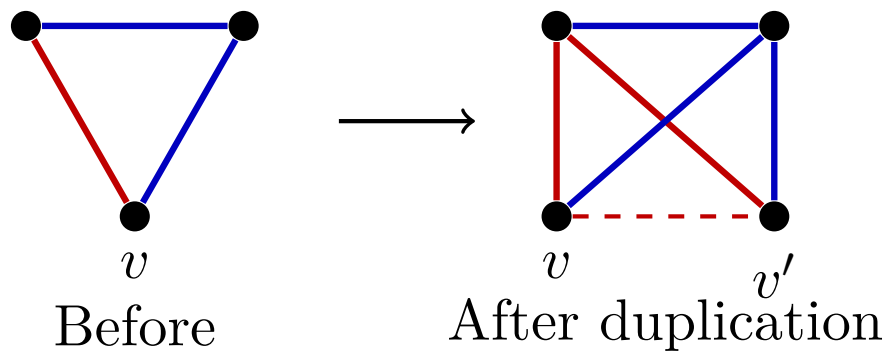
\begin{figure}[ht]
\centering
\begin{tikzpicture}[scale=.9]
\node[v,label=below:$v$] (v) at (0,0) {}; \node[v] (x) at (-.8,1.4) {}; \node[v] (y) at (.8,1.4) {};
\draw[rededge] (v)--(x); \draw[blueedge] (v)--(y); \draw[blueedge] (x)--(y);
\draw[->,thick] (1.5,.7)--(2.5,.7);
\node[v,label=below:$v$] (a) at (3.1,0) {}; \node[v,label=below:$v'$] (b) at (4.7,0) {};
\node[v] (c) at (3.1,1.4) {}; \node[v] (d) at (4.7,1.4) {};
\draw[rededge] (a)--(c) (b)--(c); \draw[blueedge] (a)--(d) (b)--(d) (c)--(d); \draw[missing] (a)--(b);
\node at (0,-.8) {Before}; \node at (3.9,-.8) {After duplication};
\end{tikzpicture}
\caption{Cowen's construction. The dashed edge is absent; both copies have identical colored connections to the other vertices.}
\end{figure}

\subsection{Why stars behave differently}
A star $K_{1,t}$ consists of a center joined to $t$ leaves. Unlike a clique, a star may contain two nonadjacent vertices as leaves. Duplicating a vertex can therefore create a forbidden star.

Consider two claws (stars with three leaves), one red and one blue. On five vertices, a red five-cycle and its complementary blue five-cycle give an avoiding coloring: every vertex has two edges of each color. On six vertices, each vertex has five incident edges, so at least three have the same color. Thus the Ramsey number is six. Deleting one edge from $K_6$ leaves four vertices of degree five, and a monochromatic claw is still unavoidable. In fact, every vertex must lose an edge, so at least three deletions are necessary. Three disjoint deletions suffice: decompose $K_6$ into five perfect matchings, discard the chosen matching, and assign two of the other matchings to each color. A perfect matching is a set of disjoint edges covering all vertices; the existence of such decompositions is recalled in Section~\ref{sec:tools}.

This example raises two distinct questions: how many edges must be deleted, and how must the deleted edges be arranged? We will see that the answer depends on the parity of the number of leaves in the stars. In one regime the deletions must be disjoint, in another their arrangement is irrelevant, and in a third they must meet a specified number of vertices. Furthermore, adding complete graph targets in new colors leaves the entire optimal deletion problem unchanged, even when the Ramsey number increases dramatically.

\subsection{The deletion parameter}
For a tuple $\mathcal G$ of targets and an integer $M$, define
\[
 D_M(\mathcal G)=\min\{|E(F)|: K_M-E(F)\avoid\mathcal G\},\qquad
 D(\mathcal G)=D_{R(\mathcal G)}(\mathcal G).
\]
Here $F$ is a graph on the vertices of $K_M$ recording exactly the deleted edges. All vertices of the host are retained. A deletion graph attaining $D(\mathcal G)$ at the Ramsey threshold is called \emph{optimal}. When comparing deletion patterns across host orders, we omit isolated vertices of the deletion graph, not of the host. For connected targets, $1\le D(\mathcal G)\le R(\mathcal G)-1$, since isolating one vertex suffices. We will use the following monotonicity observation throughout: if a deletion graph permits an avoiding coloring, then any graph on the same vertex set containing its deleted edges also permits avoidance, by restricting the coloring to the surviving edges.

\section{Degree capacity and parity}
Let $\A=(K_{1,t_1},\ldots,K_{1,t_p})$, with $p\ge1$ and $t_i\ge2$, where each target has its own color. A coloring avoids the star of color $i$ precisely when at each vertex at most $t_i-1$ incident edges have that color. For example, stars with three, four and six leaves permit respectively two, three and five edges per vertex in their colors. Their total permitted degree is ten, and two of the three permitted degrees are odd.

In general put
\[
 d_i=t_i-1,\qquad S=\sum_{i=1}^p d_i,\qquad h=|\{i:d_i\text{ is odd}\}|.
\]
Thus $S$ is the total degree capacity and $h$ counts the stars with an even number of leaves. In particular, $h\le S$ and $S\equiv h\pmod2$.

Two elementary observations explain the importance of these parameters. First, no vertex of a star-only avoiding host may have degree greater than $S$. Second, if the host has odd order, a color with an odd degree bound cannot attain that bound at every vertex: the sum of degrees must be even. Each of the $h$ such colors therefore loses at least one unit of its total degree capacity. These two constraints, separately or together, govern the answer.

\section{The main theorem and its meaning}\label{sec:main}
First consider stars alone. We may also add complete graph targets in new colors, for example triangles in two additional colors. More generally, let $\B$ be a nonempty family of forbidden colored cliques in a separate finite palette. A colored clique is a complete graph of order at least two with prescribed edge colors; a copy preserves every prescribed color. Assume this family has finite threshold $b\ge2$: every coloring of $K_b$ in its palette contains a forbidden pattern, and some coloring of $K_{b-1}$ avoids them all. For ordinary monochromatic clique targets, $b$ is their usual multicolor Ramsey number. The definitions of avoidance and deletion extend directly to these families and to the combined palette $(\A,\B)$.

For example, in a yellow-purple palette one could forbid a triangle with two yellow edges and one purple edge, as well as both monochromatic triangles. A finite threshold exists because the monochromatic triangle problem has finite threshold. This is a simple example of a family to which the following theorem applies.

\begin{theorem}[Main theorem]\label{thm:main}
Write $a=R(\A)$. The Ramsey number, minimum deletion number, and all optimal patterns for the stars are given by the following table. Isolated vertices of deletion graphs are omitted.

\vspace{10pt}

\begin{center}\renewcommand{\arraystretch}{1.4}
\begin{tabularx}{\linewidth}{@{}lccX@{}}\toprule
Condition & $a$ & $D(\A)$ & Optimal deletion graph\\\midrule
$h=0$ & $S+2$ & $(S+2)/2$ & A perfect matching on $S+2$ vertices.\\
$h>0$ even & $S+1$ & $h/2$ & Any graph with $h/2$ edges.\\
$h$ odd & $S+2$ & $(S+2+h)/2$ & Any graph on $S+2$ vertices with no isolated vertices and exactly $D(\A)$ edges.\\\bottomrule
\end{tabularx}\end{center}

\vspace{10pt}

\noindent
For every separate clique-pattern palette $\B$ as above,
\[
 R(\A,\B)=(a-1)(b-1)+1,\qquad D(\A,\B)=D(\A).
\]
Moreover, precisely the same optimal deletion graphs occur in the mixed problem, with isolated vertices restored to reach the mixed host order.
\end{theorem}

In the pure-star problem the deletion graph is on all $a$ host vertices; in the first and third rows it must have no isolated vertices. In the mixed problem those same patterns occupy only $S+2$ vertices, and all other host vertices are isolated in the deletion graph (not in the surviving host).

\subsection{Case I: every star has an odd number of leaves}
Here $h=0$. At order $S+2$, every vertex has degree $S+1$, one more than it can tolerate. Each deletion affects two vertices, so at least $(S+2)/2$ deletions are needed. Equality means that each vertex is affected exactly once; the deleted edges form a perfect matching. The theorem says this necessary condition is sufficient.

\begin{example}[Three and five leaves]
The red and blue degree capacities are two and four, so $S=6$ and $h=0$. The Ramsey number is eight. Four disjoint deletions are necessary and sufficient. Indeed, $K_8$ decomposes into seven perfect matchings, and any specified perfect matching can be included by relabeling. Delete it, assign two of the remaining matchings to red and four to blue.
\end{example}

The two-claw example from the introduction is the special case $S=4$, yielding three disjoint deletions.

\subsection{Case II: a positive even number of stars have even leaf counts}
Now $S$ is even and the threshold is $S+1$, an odd number. The complete graph has degree exactly $S$, so the total degree capacity would have to be attained at every vertex. The handshaking lemma prevents this in each of the $h$ odd-capacity colors. Each removed edge releases two units of degree capacity, so at least $h/2$ edges must be deleted. The striking conclusion is that \emph{every} arrangement of $h/2$ deletions works.

\begin{example}[Two three-vertex paths]
Write $P_k$ for the path on $k$ vertices. Since $P_3=K_{1,2}$, two path targets give $S=h=2$. Their Ramsey number is three: any two edges of a triangle meet, and two of its three edges must have the same color. Delete one edge and color the remaining two differently. No monochromatic $P_3$ remains.
\end{example}

\begin{example}[Four and six leaves]
Now $S=3+5=8$ and $h=2$. The Ramsey number is nine, yet just one deletion suffices. Decompose $K_9$ into four Hamiltonian cycles (cycles through every vertex). Remove an edge from one cycle and alternately color the resulting eight-edge path red and blue. Assign one remaining cycle to red and two to blue. The red degree is at most three and the blue degree at most five. Compare the three- and five-leaf example: increasing both star sizes increases the Ramsey number but decreases the deletion number from four to one.
\end{example}

\begin{example}[Four three-vertex paths]
Here $S=h=4$, so the threshold is five and two deletions suffice whether adjacent or disjoint. The following explicit colorings of the remaining edges illustrate both possibilities. Label the vertices $1,\ldots,5$ and write $ij$ for an edge joining $i$ and $j$.

\vspace{10pt}

\begin{center}
\begin{tabular}{lcc}\toprule
Color & Delete $12,34$ & Delete $12,23$\\\midrule
Red & $13,25$ & $13,45$\\
Blue & $14,35$ & $14,25$\\
Green & $15,24$ & $15,34$\\
Orange & $23,45$ & $24,35$\\\bottomrule
\end{tabular}
\end{center}

\vspace{10pt}

\noindent
Each column partitions all eight surviving edges into four matchings, and a matching contains no $P_3$.
\end{example}

\subsection{Case III: an odd number of stars have even leaf counts}
Here $S$ is odd and $a=S+2$ is odd. Every vertex must lose at least one edge, accounting for $S+2$ units of degree reduction. In addition, the handshaking lemma forces at least $h$ units of unused capacity. Each deleted edge lowers the total degree by two, so the minimum is at least $(S+2+h)/2$. The theorem says that this many deletions suffice exactly when they meet every vertex of the pure-star host.

\begin{example}[Five three-vertex paths]
Here $S=h=5$, $a=7$ and $D(\A)=6$. Every tree on seven vertices is an optimal deletion graph. So is the disjoint union of a triangle and a path on four vertices: it has six edges and meets all seven vertices. But six edges concentrated on fewer than seven vertices cannot work, since an untouched vertex has six incident edges and only five available colors. The edge count itself is necessary because each color contains at most three independent edges, leaving room for at most fifteen of the twenty-one original edges.
\end{example}

\begin{figure}[ht]
\centering
\begin{tikzpicture}[scale=.85]
\foreach \i in {0,1,2,3}{\node[v] (a\i) at (\i*1.05,0) {};\node[v] (b\i) at (\i*1.05+.55,0) {};\draw[thick] (a\i)--(b\i);}
\node[align=center,anchor=north] at (1.85,-.45) {Case I:\\Four disjoint edges};
\foreach \i/\x/\y in {0/5/0,1/5.6/0,2/6.2/0,3/6.8/0,4/8/0,5/8.6/.4,6/9.2/0}{\node[v] (c\i) at (\x,\y) {};}
\draw[thick] (c0)--(c1) (c2)--(c3) (c4)--(c5)--(c6);
\node at (7.4,.1) {\scriptsize or};
\node[align=center,anchor=north] at (7.1,-.45) {Case II:\\Either arrangement};
\begin{scope}[yshift=-.75cm]
\foreach \i in {0,...,6}{\node[v] (p\i) at (\i*.48,-1.8) {};}
\foreach \i in {0,...,5}{\pgfmathtruncatemacro{\j}{\i+1}\draw[thick] (p\i)--(p\j);}
\node[v] (s) at (5.3,-1.8) {};\foreach \i in {0,...,5}{\node[v] (s\i) at ($(s)+(60*\i:.65)$) {};\draw[thick] (s)--(s\i);}
\node[v] (t0) at (7,-2.1) {};\node[v] (t1) at (7.4,-1.45) {};\node[v] (t2) at (7.8,-2.1) {};\draw[thick] (t0)--(t1)--(t2)--(t0);
\foreach \i in {0,...,3}{\node[v] (q\i) at (8.2+.45*\i,-1.8) {};}
\draw[thick] (q0)--(q1)--(q2)--(q3);
\end{scope}
\node[align=center,anchor=north] at (4.6,-3.75) {Case III: six edges meeting seven vertices};
\end{tikzpicture}
\caption{Representative optimal deletion graphs in the three regimes. Only deleted edges are drawn.}
\end{figure}
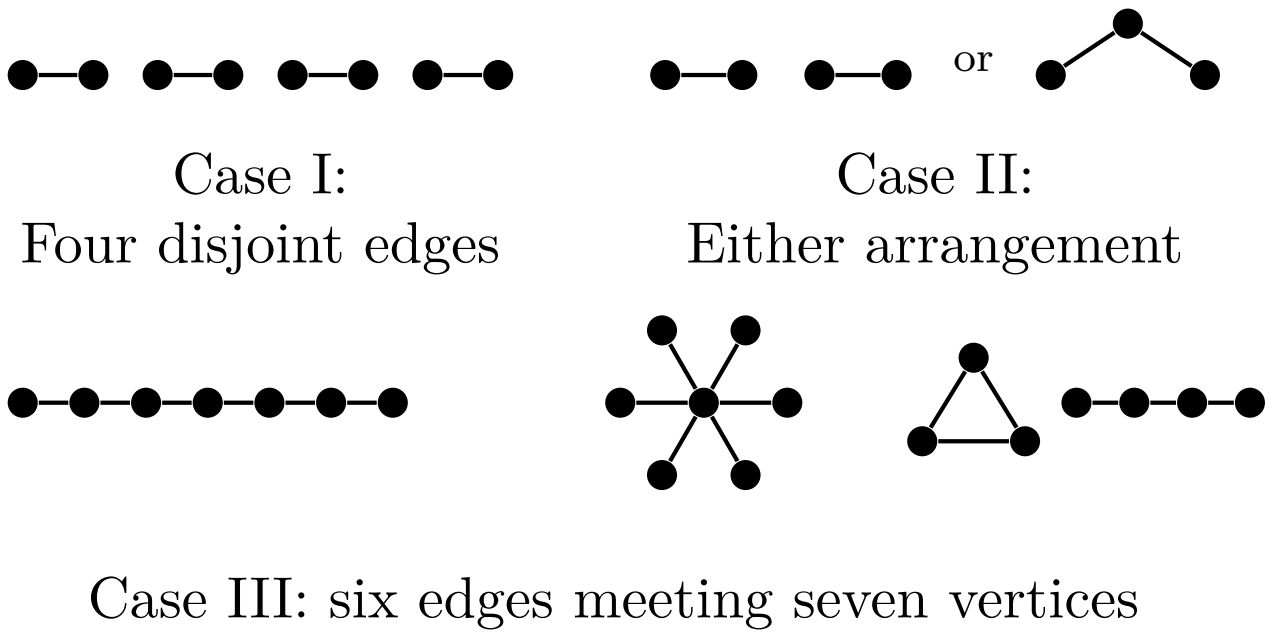

\begin{example}[One four-leaf star]\label{ex:single}
Here $S=3$, $h=1$, $a=5$ and $D(\A)=3$. Three edges meeting five vertices must form $P_3\sqcup K_2$: the degree sum is six, so exactly one vertex has degree two and the others degree one. A deleted triangle or a deleted three-leaf star fails because not all vertices are affected. Deleting a spanning four-leaf star, however, works, since the surviving graph has maximum degree three. Interestingly, this successful four-edge pattern contains no optimal three-edge pattern. This distinction motivates Section~\ref{sec:beyond}.
\end{example}

\medskip\noindent\textbf{A unique optimal pattern when $h=1$.} If $h=1$, the optimal deletion graph is, up to isomorphism,
\[
P_3\sqcup \frac{S-1}{2}K_2,
\]
where $\sqcup$ denotes disjoint union and the coefficient denotes the number of single-edge components. To see this, its $S+2$ nonisolated vertices have degree sum $2D(\A)=S+3$. Exactly one vertex has degree two and every other vertex has degree one. Its component is $P_3$, and the remaining vertices form disjoint edges. Example~\ref{ex:single} is the instance $S=3$.

\begin{corollary}\label{cor:one}
For a nonempty star tuple, alone or accompanied by a separate clique-pattern palette, one deletion at the Ramsey threshold suffices if and only if $h=2$. More generally, if $h$ is positive and even, a deletion graph destroys the Ramsey property if and only if it has at least $h/2$ edges, regardless of arrangement.
\end{corollary}
\begin{proof}
The first assertion follows from the table, using $d_i\ge1$. For the second, every choice of $h/2$ deleted edges works, and further deletions preserve avoidance.
\end{proof}

For $p$ copies of $K_{1,t}$ the deletion number is $p/2$ if both $p,t$ are even, $pt/2+1$ if $t$ is even and $p$ is odd, and $p(t-1)/2+1$ if $t$ is odd. In particular, $D(K_{1,t},K_{1,t})=1$ for even $t$ and equals $t$ for odd $t$.

\section{Adding complete graph targets: an invariance phenomenon}\label{sec:product}
The mixed part of Theorem~\ref{thm:main} is stronger than a formula for Ramsey numbers. Even though adjoining new clique colors can dramatically increase the host order, it changes neither the minimum number of deleted edges nor the list of optimal arrangements.

\begin{example}[Two paths and a triangle]
The separate thresholds are three and three, so the mixed threshold is five. Partition five vertices into groups of three and two. In the larger group remove one edge and color the other two red and blue. Color the edge of the smaller group red. Color every cross edge green. The red and blue graphs are matchings, while the green graph is bipartite and contains no triangle. Thus one deletion suffices.
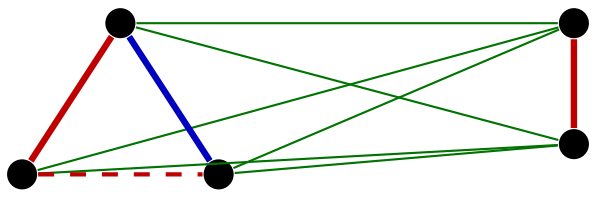
\begin{center}
\begin{tikzpicture}
\node[v] (a) at (0,1) {};\node[v] (b) at (-.65,0) {};\node[v] (c) at (.65,0) {};\node[v] (d) at (3,.2) {};\node[v] (e) at (3,1) {};
\foreach \x in {a,b,c}{\foreach \y in {d,e}{\draw[green!45!black,thin] (\x)--(\y);}}
\draw[rededge] (a)--(b) (d)--(e);\draw[blueedge] (a)--(c);\draw[missing] (b)--(c);
\end{tikzpicture}
\end{center}
\end{example}

\begin{example}[Four or five paths with additional clique targets]
Adjoin two triangle targets in new colors. Their separate Ramsey number is six, so the mixed threshold is $5(a-1)+1$. The two cases illustrate different optimal arrangements despite the same invariance phenomenon.

\vspace{10pt} 

\begin{center}
\begin{tabular}{lccc}\toprule
Star targets & Star threshold & Mixed threshold & Deletions\\\midrule
Four $P_3$ targets & 5 & 21 & 2\\
Five $P_3$ targets & 7 & 31 & 6\\\bottomrule
\end{tabular}
\end{center}

\vspace{10pt} 

\noindent
For four paths, any two deletions work, whether adjacent or disjoint. For five paths, six deletions work exactly when they meet seven vertices; every tree on seven vertices is therefore optimal. More generally, with a separate clique palette of threshold $b$, the five-path threshold is $6(b-1)+1$, and the same six-edge patterns remain optimal. In both examples fewer deletions never suffice.
\end{example}

\subsection{The product construction}
Let $a$ and $b$ be the separate thresholds. Begin with $b-1$ groups, each containing $a-1$ vertices. Inside each group use a critical star coloring. Between groups use a fixed critical coloring of $K_{b-1}$ in the clique palette: every edge joining two groups receives the color of their corresponding edge in that coloring.

No forbidden star can use more than one group, because no star color appears between groups. No forbidden colored clique can use two vertices of the same group, because no clique color appears within groups. A forbidden clique using distinct groups would already be present in the critical clique coloring. This constructs an avoiding coloring on $(a-1)(b-1)$ vertices.

Now enlarge one group to $a$ vertices. Inside it, use any optimal pure-star deletion graph and a corresponding avoiding coloring. Keep the other groups and the cross colors unchanged. The result is an avoiding coloring on $(a-1)(b-1)+1$ vertices using exactly $D(\A)$ deletions. The same construction works with any successful pure-star deletion pattern, not necessarily an optimal one. It also applies to any tuple of connected first-palette targets, not just stars (compare \cite{miralaei,budden2}); whenever the mixed threshold has the proposed product form, it gives $D(\A,\B)\le D(\A)$ for the corresponding palettes.

\begin{figure}[ht]
\centering
\begin{tikzpicture}[every node/.style={align=center}]
\foreach \i/\x/\y in {1/0/0,2/5/0,3/0/2.7,4/5/2.7}{\coordinate (g\i) at (\x,\y);}
\foreach \i/\j in {1/2,1/3,2/4,3/4}{\draw[blue!60!black,thick] (g\i)--(g\j);}
\draw[green!45!black,thick] (g1)--(g4) (g2)--(g3);
\node[draw,rounded corners,fill=red!6,minimum width=3.5cm,minimum height=1.45cm] at (g3) {Enlarged group: $a$ vertices\\Deletions only here};
\foreach \i in {1,2,4}{\node[draw,rounded corners,fill=white,minimum width=3.5cm,minimum height=1.45cm] at (g\i) {Ordinary group: $a-1$\\Avoiding star coloring};}
\end{tikzpicture}
\caption{The product construction with four groups (illustratively, $b=5$). Lines represent all edges between the corresponding groups, colored according to an avoiding clique-palette coloring.}
\end{figure}
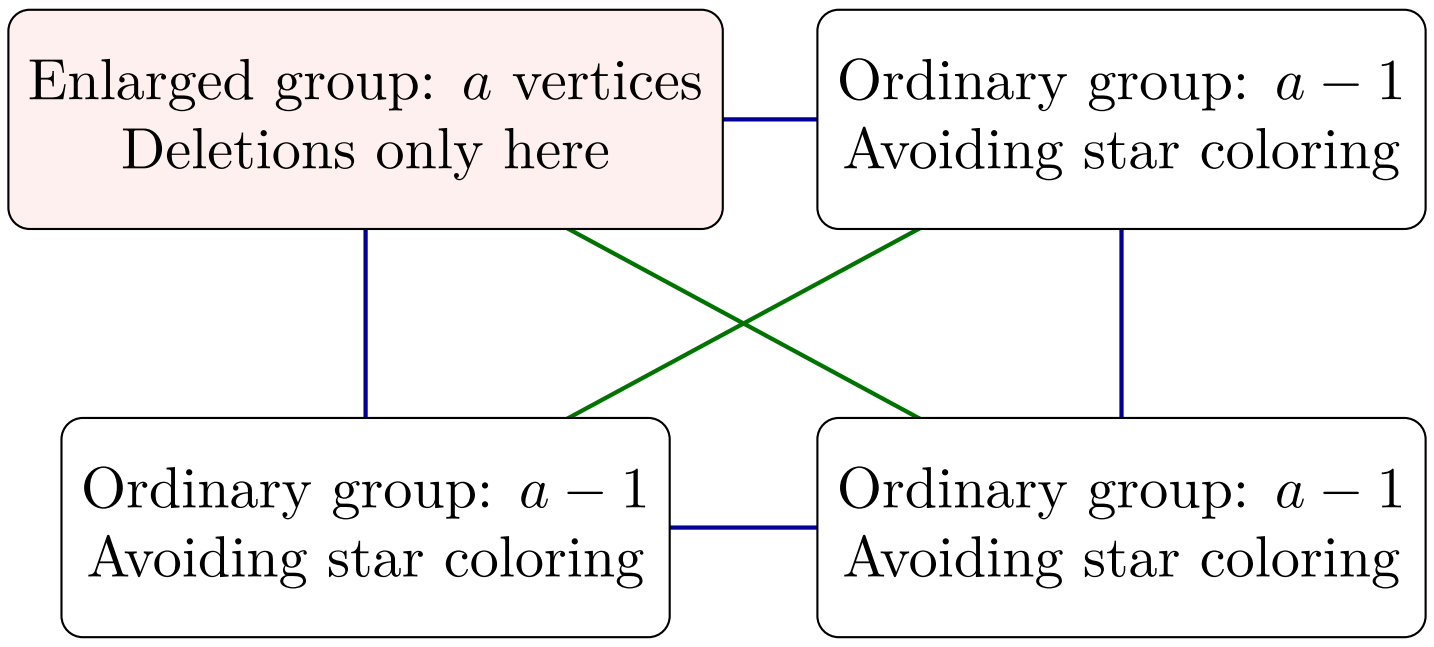

This construction proves a lower bound on the mixed Ramsey threshold and gives the proposed upper bound on deletions at that proposed threshold. It does \emph{not} establish that the threshold is correct or that fewer deletions are impossible. The reverse argument must deal with an arbitrary avoiding coloring, not just one arranged into groups. We develop the necessary tools next.

\subsection{Relation to earlier results}
The pure-star threshold is due to Burr and Roberts \cite{burr}, and the ordinary mixed threshold to Boza et al.\ \cite{boza}. Miralaei and Shahsiah \cite[Proposition 5.8 and Theorem 5.5]{miralaei} established the arbitrary $h/2$-edge deletion construction for $h=2,4,6$ and determined the ordinary mixed restricted size Ramsey number for $h=0,2,4,6$. The rainbow Hamiltonian decomposition theorem of Javadi and Miralaei \cite{javadi}, following partial results of Liu and Chen \cite{liu}, gives the construction for every positive even $h$ and the corresponding restricted size formula \cite[Theorem 1.4]{javadi}. In particular, the positive-even construction and one-edge sufficiency for ordinary mixed targets are known. Pure-star star-critical numbers were determined by Budden and DeJonge \cite[Theorems 2.4 and 2.5]{budden2} for $h=0$, odd $h$, and $h=2$, and by Luo \cite{luo} for all positive even $h$. The all-even degree-bounded coloring property also follows from \cite[Lemma 2.2 and Theorem 2.5]{miralaei}. Moreover, the proof of \cite[Theorem 5.5]{miralaei} already uses induced deletion subgraphs without isolated vertices and a group construction; this anticipates the sufficiency argument in our all-even-capacity classification. Here we also establish necessity for arbitrary deletion patterns and extend the classification to general colored-clique palettes.

Our emphasis is on the unrestricted mixed lower bounds, the zero- and odd-parity pattern classifications and localization, and the duplication obstruction, including the extension to arbitrary colored-clique palettes. The proof below retains the restoration approach, which treats both positive-even and odd parity.

\section{Preparatory results and proof techniques}\label{sec:tools}
We need two kinds of arguments. The first constructs actual colorings satisfying the degree bounds, using matchings and cycles. The second extracts information from an arbitrary mixed avoiding coloring, using independent sets and chromatic numbers. We introduce the tools in that order.

\subsection{Counting edges and attaining the degree bounds}
A matching contributes at most one unit of degree per vertex. A perfect matching contributes exactly one everywhere, and a near-perfect matching on an odd number of vertices misses exactly one vertex. A spanning 2-factor is a union of vertex-disjoint cycles covering all vertices, and contributes exactly two units of degree everywhere. For example, a color with capacity five can be built from two edge-disjoint 2-factors and one matching. These building blocks are useful because their degree contributions can be added without exceeding the prescribed capacities.

\begin{center}
\begin{tikzpicture}[scale=.85]
\foreach \i in {0,1,2}{\node[v] (a\i) at (\i*.85,0) {};\node[v] (b\i) at (\i*.85,1) {};\draw[blueedge] (a\i)--(b\i);}
\node[align=center,anchor=north] at (.85,-.65) {Perfect matching\\Degree one\\everywhere};
\foreach \i in {0,...,5}{\node[v] (c\i) at ($(5.2,.5)+(60*\i:.8)$) {};}
\foreach \i in {0,...,5}{\pgfmathtruncatemacro{\j}{mod(\i+1,6)}\draw[rededge] (c\i)--(c\j);}
\node[align=center,anchor=north] at (5.2,-.65) {Spanning 2-factor\\Degree two\\everywhere};
\end{tikzpicture}
\end{center}

We use the classical decompositions of an even-order complete graph into perfect matchings and of an odd-order complete graph into Hamiltonian cycles (see Walecki's construction \cite{alspach}). For a graph $G$, write $\Delta(G)$ for its maximum degree. A star-only coloring is avoiding exactly when the graph of color $i$ has maximum degree at most $d_i$.

\begin{proposition}\label{prop:count}
If $M\ge S+1$, then
\begin{align*}
D_M(\A)&=\binom M2-\sum_i\floor{Md_i/2}\\
&=\begin{cases}
 M(M-1-S)/2,&M\text{ even},\\
 \bigl(M(M-1-S)+h\bigr)/2,&M\text{ odd}.
\end{cases}
\end{align*}
\end{proposition}
\begin{proof}
The handshaking lemma bounds the number of edges of color $i$ by $\floor{Md_i/2}$. Summing gives the lower bound on deletions and the displayed formulas. To prove equality, it suffices to attain every color's edge bound simultaneously.

If $M$ is even, decompose $K_M$ into $M-1$ perfect matchings. Assign $d_i$ of them to color $i$. There are enough because $M-1\ge S$. Delete the unused matchings.

If $M$ is odd, decompose $K_M$ into $(M-1)/2$ Hamiltonian cycles. Give color $i$ exactly $\floor{d_i/2}$ cycles, supplying the even part of its capacity. Pair the $h$ odd-capacity colors, leaving one unpaired if necessary. For each pair, remove one edge from an unused Hamiltonian cycle and color the resulting spanning path alternately in the two colors. Each receives a matching of size $(M-1)/2$. For an unpaired color use a maximum matching of one further unused cycle. The number of cycles required is
\[
\sum_i\floor{d_i/2}+\ceil{h/2}=\ceil{S/2}\le (M-1)/2,
\]
where the inequality follows since $M-1$ is even and at least $S$. Delete all remaining unassigned edges. Each color attains its edge bound and respects its maximum degree bound.
\end{proof}

This proposition gives the minimum number of deletions at the relevant host orders, but not the classification of their arrangements. For that we need constructions which accommodate a prescribed deletion graph rather than one chosen to fit a decomposition.

\subsection{A restoration technique for prescribed deletions}
A proper edge coloring assigns different colors to incident edges, so its color classes are matchings. Our strategy is to remove some extra edges temporarily until a suitable proper edge coloring becomes available. We then restore those edges in a controlled manner, using each restored edge to combine two near-perfect matchings into a 2-factor. The temporary deletions are not part of the final deletion pattern.

\begin{lemma}\label{lem:restore}
Suppose $m$ is odd, $F$ is a graph on $m$ vertices, and $P$ is a matching consisting of nonedges of $F$. Put
\[
M=K_m-(E(F)\cup E(P)).
\]
If $M$ admits a proper edge coloring with a palette of $S$ colors (empty color classes allowed), $|E(M)|=S(m-1)/2$, and every endpoint of $P$ has degree $S-1$ in $M$, then $K_m-E(F)$ decomposes into $|E(P)|$ spanning 2-factors and $S-2|E(P)|$ near-perfect matchings.
\end{lemma}
\begin{proof}
Each of the $S$ color classes has at most $(m-1)/2$ edges. Equality in their sum forces every class to be a near-perfect matching. Thus each class misses exactly one vertex. If $xy\in E(P)$, the degree assumption says that exactly one matching misses $x$ and exactly one misses $y$. They are distinct, because a near-perfect matching cannot miss two vertices. Their union has degree two at every vertex except $x$ and $y$, where it has degree one. Restoring $xy$ makes every degree two, giving a spanning 2-factor. Distinct edges of $P$ use distinct pairs of matchings: their endpoints are distinct, and each matching misses only one vertex. After all restorations the unused matchings remain unchanged, giving the claimed decomposition.
\end{proof}

\begin{example}[The restoration operation on five vertices]
Let $F$ have edges $ab,bc,de$, so $F=P_3\sqcup K_2$. Temporarily delete $ac$ as well. The remaining graph is $K_{3,2}$ with parts $\{a,b,c\}$ and $\{d,e\}$. A proper three-edge coloring consists of
\[
M_1=\{ad,be\},\qquad M_2=\{bd,ce\},\qquad M_3=\{cd,ae\}.
\]
As illustrated in Figure~\ref{fig:restoration}, the first misses $c$ and the second misses $a$. Restore $ac$ and combine the first two matchings into the cycle $a,d,b,e,c,a$. The third matching is untouched. Thus all seven edges of $K_5-E(F)$ are partitioned into one spanning 2-factor and one near-perfect matching.
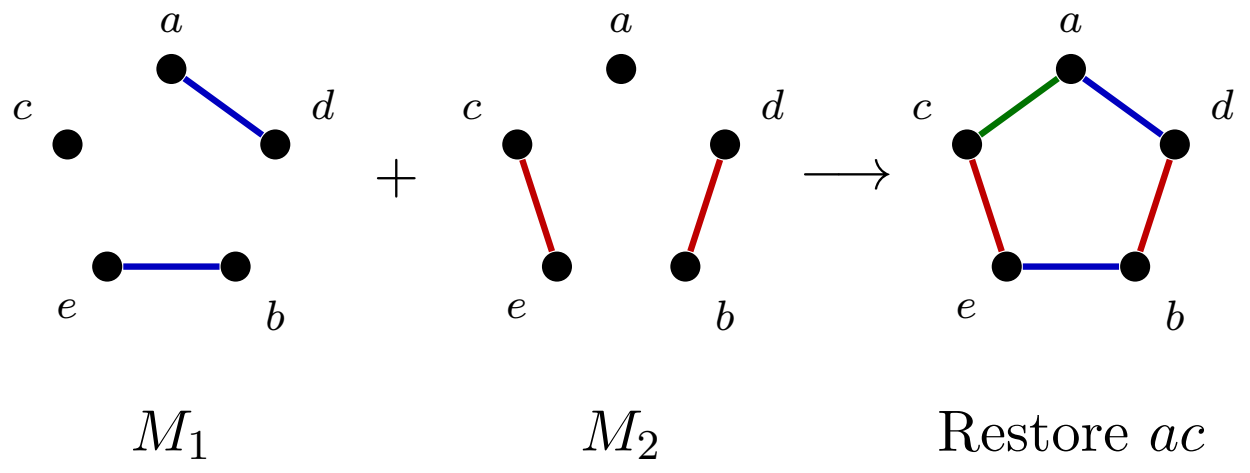
\begin{figure}[H]
\centering
\begin{tikzpicture}[scale=.85]
\foreach \j in {0,1,2}{
\foreach \i/\n in {0/a,1/d,2/b,3/e,4/c}{\node[v,label={[font=\scriptsize]90-72*\i:$\n$}] (\n\j) at ($(3.5*\j,0)+(90-72*\i:.85)$) {};}}
\draw[blueedge] (a0)--(d0) (b0)--(e0);\draw[rededge] (d1)--(b1) (e1)--(c1);
\draw[blueedge] (a2)--(d2) (b2)--(e2);\draw[rededge] (d2)--(b2) (e2)--(c2);\draw[green!45!black,very thick] (c2)--(a2);
\node at (1.75,0) {$+$};\node at (5.25,0) {$\longrightarrow$};
\node[anchor=north] at (0,-1.65) {$M_1$};\node[anchor=north] at (3.5,-1.65) {$M_2$};\node[anchor=north] at (7,-1.65) {Restore $ac$};
\end{tikzpicture}
\caption{Restoring the temporarily deleted edge $ac$ combines two near-perfect matchings into a spanning 2-factor. The original matchings are blue and red, and the restored edge is green. The third matching is not drawn.}
\label{fig:restoration}
\end{figure}
\end{example}

\subsection{Two high-degree edge-coloring tools}
The restoration lemma requires a proper edge coloring with exactly the specified number of available colors. We use two established results in the literature. Plantholt's theorem \cite{plantholt} states that a simple graph on $2u+1$ vertices with maximum degree $2u$ and at most $2u^2$ edges admits a proper $2u$-edge coloring. For the odd-parity construction we use the following established high-degree case of the overfull conjecture: if a simple graph on $m$ vertices has maximum degree $\Delta\ge m-3$ with $\Delta>m/3$, then it admits a proper $\Delta$-edge coloring whenever it has no subgraph on $u$ vertices with more than $\Delta\lfloor u/2\rfloor$ edges. This is the Chetwynd--Hilton result \cite{chetwynd} (see also \cite{shan}); we need only the case $\Delta=m-2$.

\begin{lemma}\label{lem:high}
Let $S$ be positive and odd and let $M$ be a simple graph on $m=S+2$ vertices. If $\Delta(M)\le S$ and
\begin{equation}\label{eq:high}
|E(M)|\le S(m-1)/2,
\end{equation}
then $M$ admits a proper edge coloring with at most $S$ colors.
\end{lemma}
\begin{proof}
For $S=1$, the degree bound suffices. If $\Delta(M)<S$, Vizing's theorem \cite{diestel} gives the result. Otherwise $\Delta(M)=S=m-2$ and $S\ge3$.

A subgraph on $u$ vertices is called $S$-overfull if it has more than $S\floor{u/2}$ edges. Such a subgraph cannot be properly edge-colored with $S$ colors, because each matching contains at most $\floor{u/2}$ edges. We check that no such obstruction occurs here. An even-order subgraph has at most $Su/2$ edges by the degree bound. A proper odd-order vertex set has $u\le m-2=S$ vertices, and hence at most $\binom u2\le S(u-1)/2$ edges. Finally, the spanning case follows from \eqref{eq:high}. The Chetwynd--Hilton theorem (valid for maximum degree at least $m-3$ in the range $\Delta(M)>m/3$) now yields a proper $S$-edge coloring.
\end{proof}

The following lemma gives the needed building blocks for any prescribed deletion graph without isolated vertices at the odd threshold. Its advantage is that it is independent of the particular capacities $d_i$.

\begin{lemma}\label{lem:odd}
Let $S$ be positive and odd, and let $F$ be a graph without isolated vertices on $m=S+2$ vertices. Write $f=|E(F)|$ and $G=K_m-E(F)$.
\begin{enumerate}
\item If $f\ge S+1$, then $G$ decomposes into $S$ matchings, allowing empty matchings.
\item If $f<S+1$, put $q=S+1-f$. Then $G$ decomposes into $q$ spanning 2-factors and $S-2q$ near-perfect matchings.
\end{enumerate}
\end{lemma}
\begin{proof}
Every vertex meets a deleted edge, so $\Delta(G)\le S$. If $f\ge S+1$, then $|E(G)|\le S(m-1)/2$, and Lemma~\ref{lem:high} proves (1).

Suppose instead $f<S+1$. The absence of isolates implies $f\ge (S+3)/2$, and therefore $1\le q\le (S-1)/2$. We need $q$ temporary edges with distinct endpoints, each endpoint having degree $S$ in $G$. Vertices of degree one in $F$ are precisely such vertices. Since
\[
\sum_{v\in V(F)}(\deg_F(v)-1)=2f-m,
\]
at most $2f-m$ vertices have degree at least two in $F$. Thus at least $2m-2f=2q+2$ vertices have degree one.

Choose $q$ disjoint nonedges of $F$ among these degree-one vertices to form a matching $P$. This is possible greedily: the graph induced on the degree-one vertices has maximum degree at most one, and at least four unused vertices remain before the last choice. Any such set contains a pair which is not an edge of $F$.

Temporarily remove $P$ from $G$, obtaining $M=G-E(P)$. Since $f+q=S+1$, we have $|E(M)|=S(m-1)/2$. Each endpoint of $P$ has degree $S-1$ in $M$, and $\Delta(M)\le S$. Lemma~\ref{lem:high} provides a proper $S$-edge coloring, allowing empty classes. Apply Lemma~\ref{lem:restore} to obtain the decomposition in (2).
\end{proof}

\subsection{The auxiliary graph: separating the two palettes}\label{sec:aux}
The product construction shows that an optimal star deletion pattern can be placed inside a single group. But an arbitrary mixed avoiding coloring need not exhibit any such grouping. To prove the reverse direction, we need a way to recover information about the stars without assuming the construction's form.

Given a mixed avoiding coloring of $K_N-E(F)$, let $J_i$ be the graph of star color $i$, and form a graph $L$ on all $N$ vertices by setting
\begin{equation}\label{eq:aux}
E(L)=E(F)\cup\bigcup_{i=1}^p E(J_i).
\end{equation}
The union is edge-disjoint. The remaining pairs are precisely the present edges colored in the clique palette. An independent set in a graph is a set with no edges between its vertices; denote the largest size of such a set in $L$ by $\alpha(L)$. An independent set of size $b$ in $L$ would give a complete graph on $b$ vertices entirely colored in the clique palette. By the definition of $b$, it would contain a forbidden clique pattern. Hence
\begin{equation}\label{eq:alpha}
\alpha(L)\le b-1.
\end{equation}
There are two further observations. First, every vertex not incident with a deleted edge has degree at most $S$ in $L$. Second, a clique on $a$ vertices in $L$ has no clique-palette edges between its vertices in the original coloring. Its surviving edges therefore give a pure-star avoiding coloring. We can use the pure-star deletion results on that set.

\begin{lemma}\label{lem:local}
Let $b\ge2$ and suppose $L$ is a graph on $(S+1)(b-1)+1$ vertices with $\alpha(L)\le b-1$. Suppose $X\subseteq V(L)$ has at most $2S+2$ vertices and every vertex outside $X$ has degree at most $S$ in $L$. Then $L$ contains a clique of order $S+2$.
\end{lemma}
\begin{proof}
Greedily choose $b-2$ independent vertices outside $X$, deleting each chosen vertex and its remaining neighbors from consideration. At each step at most $S+1$ vertices are removed. For $b\ge3$, immediately before the last selection at least $2S+3$ vertices remain, so some vertex outside $X$ is available. For $b=2$, no selection is necessary.

After these selections at least $S+2$ vertices remain, all nonadjacent to the chosen vertices. If two remaining vertices were nonadjacent, together with the $b-2$ chosen vertices they would give an independent set of size $b$, contrary to the hypothesis. Thus the remaining vertices form a clique.
\end{proof}

\subsection{Why vertex-critical graphs enter the argument}
In the positive-even case the host has $S(b-1)+1$ vertices, rather than $(S+1)(b-1)+1$. Here our goal is to prove that too few deletions would make $L$ properly vertex-colorable with $S$ colors. This would contradict \eqref{eq:alpha}: by the pigeonhole principle one color class would have at least $b$ vertices, and a proper vertex-color class is independent. These vertex colors of $L$ are auxiliary labels, unrelated to the original Ramsey edge colors.

Write $\chi(Q)$ for the chromatic number of a graph $Q$. A graph is $k$-critical if $\chi(Q)=k$ and every proper subgraph is $(k-1)$-colorable. If a graph cannot be colored with $S$ colors, it contains a minimal subgraph with this property; that subgraph is $(S+1)$-critical. Such a subgraph has minimum degree at least $S$, since a vertex of smaller degree could be colored after the rest. We will also need the following stronger edge bound in the even-order case.

\begin{lemma}\label{lem:dirac}
If $k\ge5$ is odd and $Q$ is a $k$-critical graph of even order $m$, then
\[
2|E(Q)|>(k-1)m+k-3.
\]
\end{lemma}
\begin{proof}
Since $m$ is even, $Q$ is not $K_k$. Dirac's numerical bound for noncomplete $k$-critical graphs gives $2|E(Q)|\ge(k-1)m+k-3$ \cite{dirac1}. The equality characterization \cite{dirac2} is essential here: equality is possible only at order $2k-1$, which is odd. Since $m$ is even, the inequality is strict.
\end{proof}

\section{Proof of the main theorem}\label{sec:proof}
We now prove Theorem~\ref{thm:main}. The argument has three stages: solve the pure-star problem including its optimal arrangements; use the product construction for mixed upper bounds; and show that an arbitrary mixed avoiding coloring must have at least the same number of deletions and, at equality, the same patterns. Throughout write $f_0=D(\A)$.

\subsection{Pure-star Ramsey thresholds and minimum numbers}
At order $S+2$ each vertex has degree $S+1$, so the complete graph forces a star. At order $S+1$, Proposition~\ref{prop:count} shows that the minimum number of deletions is zero unless $h$ is positive and even: when $S$ is odd the order is even; when $S$ is even the order is odd and the minimum is $h/2$. In the exceptional positive-even case, $K_S$ has an avoiding coloring by distributing its $S-1$ perfect matchings among the colors within their capacities, whose sum is $S$. Consequently
\[
a=\begin{cases}S+1,&h>0\text{ even},\\S+2,&h=0\text{ or }h\text{ odd}.\end{cases}
\]
Substituting $M=a$ in Proposition~\ref{prop:count} gives the three minimum deletion numbers in the theorem. We must still show exactly which patterns of those sizes work.

\subsection{Pure-star optimal patterns: Case I (\texorpdfstring{$h=0$}{h=0})}
Here $a=S+2$ is even and $f_0=a/2$. In an avoiding host every vertex has degree at most $S$, so every vertex must meet a deleted edge. The $a/2$ deleted edges must therefore form a perfect matching. Conversely, any perfect matching extends to a decomposition of $K_a$ into perfect matchings (relabel a fixed decomposition). Delete the prescribed matching and assign $d_i$ of the remaining matchings to color $i$. There are exactly $S$ remaining matchings, so every edge is assigned and the degree bounds hold.

\subsection{Pure-star optimal patterns: Case II (\texorpdfstring{$h>0$}{h>0} even)}
Now $m=a=S+1$ is odd and $f_0=h/2$. Let $F$ be \emph{any} graph of $h/2$ deleted edges on these vertices. It has at least $S-h+1$ isolated vertices, since its edges can meet at most $h$ vertices. Choose a matching $P$ of $(S-h)/2$ edges among those isolates. This temporarily removes an additional edge from each of $S-h$ distinct vertices, leaving at least one vertex untouched by both $F$ and $P$.

The graph $M=K_m-(E(F)\cup E(P))$ therefore has a universal vertex (one adjacent to every other vertex), maximum degree $S$, and
\[
|E(M)|=\binom{S+1}{2}-h/2-(S-h)/2=S(m-1)/2.
\]
Plantholt's theorem with $2u=S$ gives a proper $S$-edge coloring of $M$. Every endpoint of $P$ has degree $S-1$ in $M$, so Lemma~\ref{lem:restore} gives a decomposition of $K_m-E(F)$ into $(S-h)/2$ spanning 2-factors and $h$ near-perfect matchings. Give color $i$ exactly $\floor{d_i/2}$ factors and, if $d_i$ is odd, one matching. The number of factors requested is $(S-h)/2$, the number of matchings requested is $h$, and each color respects its degree bound. Thus every minimum deletion pattern works.

The same conclusion also follows from the rainbow Hamiltonian decomposition theorem \cite{javadi}, by placing the deleted edges on distinct cycles and splitting the remaining paths into matchings. Our restoration proof has the additional benefit of preparing the odd case.

\subsection{Pure-star optimal patterns: Case III (\texorpdfstring{$h$}{h} odd)}
Here $a=S+2$ is odd and $f_0=(S+2+h)/2$. The maximum-degree bound forces every vertex to meet a deleted edge. Conversely, suppose $F$ has no isolates and exactly $f_0$ edges. Put
\[
q=S+1-f_0=(S-h)/2.
\]
If $q=0$, Lemma~\ref{lem:odd}(1) gives $S$ matchings, which can be grouped into sets of sizes $d_i$. If $q>0$, Lemma~\ref{lem:odd}(2) gives $q$ spanning 2-factors and $S-2q=h$ near-perfect matchings. Assign $\floor{d_i/2}$ factors and one matching for each odd $d_i$, as in Case II. This gives the required avoiding coloring, completing the pure-star classification.

\subsection{The mixed construction}
Set $N_0=(a-1)(b-1)+1$. The product construction of Section~\ref{sec:product} gives an avoiding coloring on $N_0-1$ vertices and realizes every optimal pure-star deletion pattern on $N_0$ vertices. It remains to rule out fewer than $f_0=D(\A)$ deletions at order $N_0$ and to show that no other optimal patterns occur.

\subsection{Mixed lower bound and optimal-pattern necessity: Cases I and III}
Suppose $h=0$ or $h$ is odd, so $N_0=(S+1)(b-1)+1$. Suppose $K_{N_0}-E(F)$ has a mixed avoiding coloring with $f=|E(F)|\le f_0$. Form $L$ as in \eqref{eq:aux}. Write $X$ for the vertices incident with deleted edges. Because each deletion has two endpoints,
\[
|X|\le 2f\le 2f_0=S+2+h\le2S+2.
\]
Every vertex outside $X$ has degree at most $S$ in $L$, and $\alpha(L)\le b-1$. Lemma~\ref{lem:local} gives a clique on a set $U$ of $a=S+2$ vertices of $L$.

By the definition of $L$, all surviving edges between vertices of $U$ are in the star palette. The restriction is therefore a pure-star avoiding coloring of $K_a-E(F[U])$, where $F[U]$ denotes the induced deletion graph on $U$. The pure-star result gives
\[
f_0\le |E(F[U])|\le |E(F)|\le f_0.
\]
All inequalities are equalities. Thus fewer than $f_0$ deletions cannot work. Furthermore, all deleted edges lie in $U$, and their arrangement is one of the optimal pure-star patterns. This establishes both the lower bound and the structural assertion in these two regimes.

\subsection{Mixed lower bound: Case II}
Now $h>0$ is even and $N_0=S(b-1)+1$. Suppose an avoiding coloring exists with $f=|E(F)|<h/2$. Thus $2f\le h-2\le S-2$. We will prove that $L$ is $S$-colorable, contradicting \eqref{eq:alpha} by the pigeonhole argument explained in Section~\ref{sec:aux} and the following discussion of critical graphs.

If $S=2$, then $d_1=d_2=1$ and $f=0$. The graph $L$ is a union of two edge-disjoint matchings, whose components are paths, even cycles, or isolated vertices. It is bipartite, as required. Assume henceforth $S\ge4$.

If $L$ is not $S$-colorable, choose a minimal subgraph $Q$ which is not $S$-colorable. It is $(S+1)$-critical. Put $m=|V(Q)|$. Its minimum degree is at least $S$. The edges of $Q$ belong either to star colors or to the deletion graph. For each star color $i$ there are at most $\floor{md_i/2}$ edges of that color in $Q$, by the handshaking lemma. There are at most $f$ deletion edges in $Q$. Hence
\begin{equation}\label{eq:critical}
Sm\le2|E(Q)|\le 2\sum_i\floor{md_i/2}+2f.
\end{equation}
We consider the parity of $m$.

If $m$ is odd, the right-hand side equals $Sm-h+2f<Sm$, a contradiction. This is precisely the parity loss that governed the pure-star case.

If $m$ is even, Lemma~\ref{lem:dirac} with $k=S+1$ gives $2|E(Q)|>Sm+S-2$. But \eqref{eq:critical} gives $2|E(Q)|\le Sm+2f\le Sm+S-2$, again a contradiction. Here critical-graph theory provides the extra obstruction when the handshaking parity argument alone is insufficient.

Therefore $L$ is $S$-colorable, and one of its independent color classes has size at least $b$. This contradicts \eqref{eq:alpha}. The assumed mixed avoiding coloring cannot exist.

\subsection{Completion of the proof}
In all cases $f_0>0$, so the lower bound rules out an avoiding coloring of $K_{N_0}$ itself. The product construction gives one on $K_{N_0-1}$; hence $R(\A,\B)=N_0$. The mixed deletion number is exactly $f_0$. The product construction realizes every optimal pure-star pattern. In Cases I and III the lower bound proof also established necessity of those patterns. In Case II every graph with $h/2$ edges has at most $h\le S$ nonisolated vertices, so every such graph fits inside the enlarged group of $S+1$ vertices. These observations prove all assertions of Theorem~\ref{thm:main}.\qed

\section{Beyond optimal edge deletion}\label{sec:beyond}
The main theorem describes the fewest deletions needed and every arrangement attaining that number. But a deletion graph with more edges need not contain an optimal pattern. Example~\ref{ex:single} already showed this: a spanning four-leaf deletion star destroys the Ramsey property for a single four-leaf target, but no three of its edges cover all five vertices.

For a deletion graph $F$, write $\supp(F)=\{v\in V(F):\deg_F(v)>0\}$ for its support, the set of vertices affected by at least one deletion. In the mixed odd case it will be important not merely to count affected vertices, but to find a small set containing enough deletions internally.

\begin{theorem}[Arbitrary deletion patterns]\label{thm:beyond}
Write $a=R(\A)$, $f_0=D(\A)$ and $N=R(\A,\B)$ in the mixed case. For a deletion graph $F$ on the relevant host vertex set, the following conditions characterize avoidance on $K_a-E(F)$ in the pure-star case and on $K_N-E(F)$ in the mixed case:

\vspace{10pt} 

\begin{center}
\renewcommand{\arraystretch}{1.45}
\begin{tabularx}{\linewidth}{@{}l>{\raggedright\arraybackslash}p{.29\linewidth}X@{}}\toprule
Condition & Pure stars & Mixed targets\\\midrule
$h=0$ & $F$ has no isolates. & $|\supp(F)|\ge S+2$.\\
$h>0$ even & $|E(F)|\ge f_0$. & $|E(F)|\ge f_0$.\\
$h$ odd & $F$ has no isolates and $|E(F)|\ge f_0$. & Some $U\subseteq V(F)$ with $|U|=a$ has the property that $F[U]$ has no isolates and $|E(F[U])|\ge f_0$.\\\bottomrule
\end{tabularx}
\end{center}

\vspace{10pt} 

\noindent
Only the odd-$h$ mixed equivalence requires the additional hypothesis $|\supp(F)|\le2S+2$ (in particular, this holds if $|E(F)|\le S+1$). Its sufficient direction holds without this hypothesis. No sharpness claim is made for the bound $2S+2$.
\end{theorem}

The three regimes have different controlling quantities. For $h=0$, only the number of affected vertices matters in the mixed problem. For positive even $h$, only the number of edges matters. For odd $h$, the local structure matters, within the stated support bound.

\begin{example}[A claw and a four-vertex clique]\label{ex:clawclique}
The claw has $S=2$, $h=0$, $a=4$, $f_0=2$. The additional $K_4$ has threshold $b=4$, so the mixed threshold is ten. Two disjoint deletions work, while two adjacent deletions do not. Even deleting the three edges of a triangle fails because only three vertices are affected. Five independent deletions work (they affect ten vertices). Thus more deletions can be less effective if concentrated on too few vertices.
\begin{center}
\begin{tikzpicture}
\foreach \i/\x/\y in {1/0/0,2/.65/0,3/1.2/0,4/1.85/0,5/4/0,6/5/0,7/4.5/.85}{\node[v] (d\i) at (\x,\y) {};}
\draw[thick] (d1)--(d2) (d3)--(d4) (d5)--(d6)--(d7)--(d5);
\node[align=center,anchor=north] at (.925,-.65) {Two disjoint\\edges succeed};\node[align=center,anchor=north] at (4.5,-.65) {Three triangle\\edges fail};
\end{tikzpicture}
\end{center}
\end{example}

\begin{example}[A four-leaf star and a triangle]
The star has $S=3$, $h=1$, $a=5$, $f_0=3$. The mixed threshold is $(5-1)(3-1)+1=9$. Three deleted edges forming $P_3\sqcup K_2$ work, and so does a four-edge deletion star. Four independent deleted edges, however, cannot work: their support has eight vertices, within the bound $2S+2=8$, and every induced subgraph of a matching on five vertices has an isolated vertex. The local criterion in Theorem~\ref{thm:beyond} therefore fails.
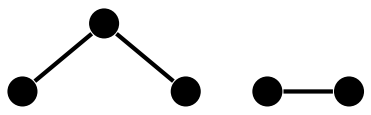
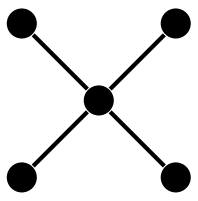
\begin{center}
\begin{tikzpicture}[scale=.9]
\node[v] (a) at (0,0) {};\node[v] (b) at (.6,.5) {};\node[v] (c) at (1.2,0) {};\node[v] (d) at (1.8,0) {};\node[v] (e) at (2.4,0) {};\draw[thick] (a)--(b)--(c) (d)--(e);
\node[v] (s) at (5,.25) {};\foreach \i in {45,135,225,315}{\node[v] (v\i) at ($(s)+(\i:.8)$) {};\draw[thick] (s)--(v\i);}
\node[align=center,anchor=north] at (1.2,-.85) {Optimal:\\Three edges};\node[align=center,anchor=north] at (5,-.85) {Successful:\\Four edges};
\end{tikzpicture}
\end{center}
The second successful pattern does not contain the first, even as an unlabeled subgraph.
\end{example}

\subsection{Proof of the pure-star assertions}
\emph{Case I.} We prove the stronger fact that if all $d_i$ are even, any graph $G$ has an avoiding star coloring exactly when $\Delta(G)\le S$. Necessity is immediate. For sufficiency, take two disjoint copies of $G$ and add $S-\deg_G(v)$ parallel edges between each vertex $v$ and its counterpart. This produces a loopless $S$-regular multigraph. Since $S$ is even, orient each component along an Euler tour, so every vertex has indegree and outdegree $S/2$. Split each vertex into a left and a right copy, and represent each directed edge by an edge from its tail's left copy to its head's right copy. The resulting bipartite multigraph is $S/2$-regular. By Hall's theorem it decomposes into $S/2$ perfect matchings (remove a perfect matching repeatedly). Returning to the directed multigraph gives $S/2$ spanning 2-regular factors. Restricting each to the first copy of $G$ gives subgraphs of maximum degree at most two, partitioning its edges. Group $d_i/2$ of these subgraphs into color $i$. All degree bounds hold. At order $S+2$, the condition $\Delta(G)\le S$ means precisely that every vertex meets a deleted edge.

\emph{Case II.} Corollary~\ref{cor:one} gives the result: every minimum pattern works and further deletions preserve avoidance.

\emph{Case III.} The degree bound forces $F$ to have no isolates and the main theorem gives $f=|E(F)|\ge f_0$. Conversely, assume both conditions. If $f\ge S+1$, Lemma~\ref{lem:odd}(1) supplies $S$ matchings, which can be grouped in sets of sizes $d_i$. If $f<S+1$, put $q=S+1-f$. Then
\[
0<q\le S+1-f_0=(S-h)/2=\sum_i\floor{d_i/2}.
\]
Lemma~\ref{lem:odd}(2) supplies $q$ spanning 2-factors and $S-2q$ near-perfect matchings. Choose integers $k_i$ with $0\le k_i\le\floor{d_i/2}$ and $\sum_i k_i=q$; they exist because the sum of the upper bounds is at least $q$. Assign $k_i$ factors and $d_i-2k_i$ matchings to color $i$. Every factor and matching is used and each color has maximum degree at most $d_i$. Thus the coloring avoids $\A$.

\subsection{The mixed local criterion}
Suppose $h=0$ or $h$ is odd. Then $N=(S+1)(b-1)+1$. Assume $|\supp(F)|\le2S+2$ and an avoiding mixed coloring exists. Form the auxiliary graph $L$ as before and take $X=\supp(F)$. Outside $X$ degrees are at most $S$, and $\alpha(L)\le b-1$. By Lemma~\ref{lem:local}, $L$ contains a clique on a set $U$ of $a=S+2$ vertices. Its surviving edges in the original host have only star colors. By the pure-star classification just proved, $F[U]$ has no isolated vertices and at least $f_0$ edges.

Conversely, suppose such a set $U$ exists. The pure-star criterion provides an avoiding coloring of $K_a-E(F[U])$. Use $U$ as the enlarged group of the product construction and subsequently remove every remaining edge prescribed by $F$. This gives an avoiding mixed coloring, without any support bound. As $|\supp(F)|\le2|E(F)|$, necessity holds in particular whenever $|E(F)|\le S+1$. This proves the mixed odd-case assertion.

\subsection{Removing the support restriction in Case I}
Assume $h=0$, so $a=S+2$ is even. If $|X|<a$, the preceding local necessity argument applies (since $|X|\le2S+2$), but there is no set of $a$ vertices inducing a deletion graph without isolates. Hence the host is forcing.

If $|X|\ge a$, begin with the graph $F[X]$, which has no isolated vertices. We show it contains an induced subgraph on exactly $a$ vertices without isolates. As long as its order exceeds $a$, if some component has at least three vertices, remove a leaf of a spanning tree of that component. The remaining vertices still induce a connected graph of order at least two, so no isolated vertices are created. If all components are single edges, its order is even; remove one entire edge component. Since $a$ is even, this step cannot reduce the order below $a$. Each step decreases the order, so the procedure terminates at an induced subgraph $F[U]$ on exactly $a$ vertices without isolates. It has at least $a/2=f_0$ edges, and the unrestricted sufficient direction of the local criterion applies. This proves the mixed zero-case assertion for arbitrary support.

The positive-even mixed assertion is Corollary~\ref{cor:one}. All assertions of Theorem~\ref{thm:beyond} are proved.\qed

\section{Recovering Cowen's conclusion without Cowen's construction}\label{sec:cowen}
Corollary~\ref{cor:one} shows that the exact analogue of Cowen's one-edge conclusion holds for a nonempty star tuple precisely when two of its stars have an even number of leaves. The conclusion remains true with any additional clique palette. But is it possible to prove these cases simply by duplicating a vertex, as Cowen did?

The smallest example gives a negative answer. For two $P_3$ targets, the critical coloring consists of one edge, say red. Duplicating either endpoint produces two incident red edges and therefore a forbidden red $P_3$. Yet coloring the two surviving edges differently avoids both targets.

\begin{figure}[ht]
\centering
\begin{tikzpicture}[scale=.95]
\foreach \i in {0,1}{\node[v] (a\i) at (4*\i,1.2) {};\node[v] (b\i) at (4*\i-.8,0) {};\node[v] (c\i) at (4*\i+.8,0) {};\draw[rededge] (a\i)--(b\i);\draw[missing] (b\i)--(c\i);}
\draw[rededge] (a0)--(c0);\draw[blueedge] (a1)--(c1);
\node[align=center,anchor=north] at (0,-.65) {Duplication fails\\Monochromatic\\path};\node[align=center,anchor=north] at (4,-.65) {Avoiding coloring\\Two different\\colors};
\end{tikzpicture}
\caption{The smallest example of one-edge deletion without duplication.}
\end{figure}
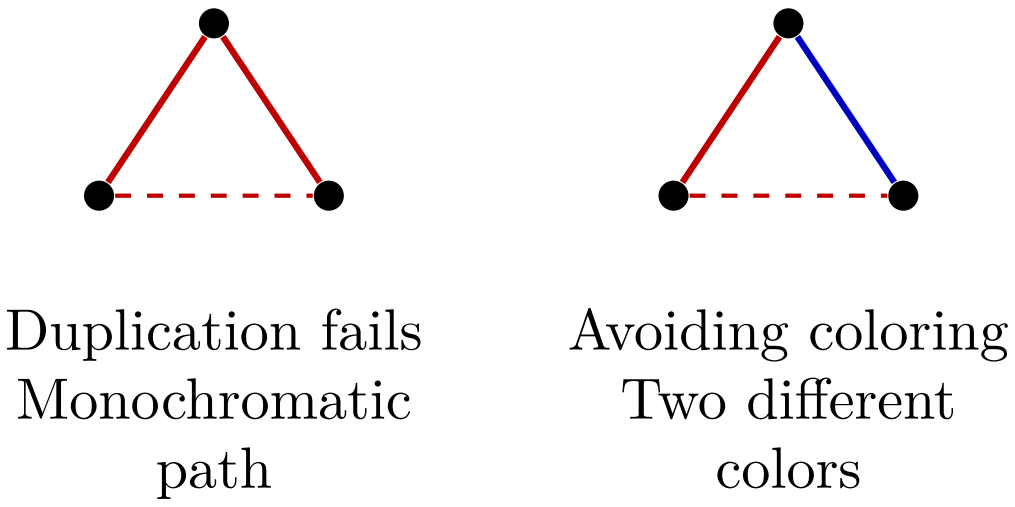

In fact, the same obstruction occurs in every one-edge star case, even when extra clique colors are present.

\begin{theorem}\label{thm:dup}
Suppose $h=2$. For the pure star tuple $\A$, or the mixed tuple $(\A,\B)$, let $n$ be its Ramsey threshold. Deleting one edge from $K_n$ destroys the Ramsey property, but no avoiding coloring of $K_n-e$ can be obtained by duplicating a vertex of a critical coloring of $K_{n-1}$.
\end{theorem}
\begin{proof}
The deletion assertion is Corollary~\ref{cor:one}. We prove the obstruction first for pure stars and then for mixed targets.

\emph{Pure stars.} Here $a=S+1$ is odd. In an avoiding coloring of $K_a-uv$, let $J_i$ be the graph of star color $i$, and write $\deg_i(w)$ for the degree of vertex $w$ in $J_i$. Its unused capacity in that color is $\varepsilon_i(w)=d_i-\deg_i(w)\ge0$. All vertices except $u,v$ have degree $S$, and therefore have no unused capacity in any color. Each of $u,v$ has degree $S-1$, hence exactly one unit of unused capacity across all colors. For each of the two odd $d_i$,
\[
\sum_w\varepsilon_i(w)=ad_i-2|E(J_i)|
\]
is odd and consequently at least one. There are only two units of unused capacity in total, so each of the two odd-capacity colors must receive exactly one, at different endpoints of the missing edge. Thus the color-degree vectors of $u,v$ are different. Duplicated vertices would have identical colored neighborhoods, and in particular identical color-degree vectors. This is impossible.

\emph{Mixed targets.} Suppose the endpoints $u,v$ of the unique missing edge have identical colored neighborhoods. Form $L$ as in \eqref{eq:aux}. If $S=2$, both star colors are matchings. If either $u$ or $v$ were incident with a star-colored edge, identical colored neighborhoods would give two edges of that color meeting at their common neighbor, a contradiction. Hence $L$ consists of the isolated component $uv$ and, elsewhere, the union of two edge-disjoint matchings. It is bipartite. Since $n=2(b-1)+1$, it has an independent set of size at least $b$, contradicting \eqref{eq:alpha}.

Suppose $S\ge4$. Because $n=S(b-1)+1$ and $\alpha(L)\le b-1$, we have $\chi(L)>S$. Choose an $(S+1)$-critical subgraph $Q$ of order $m$. Inequality \eqref{eq:critical} applies with $f=1$. For even $m$, Lemma~\ref{lem:dirac} yields
\[
2|E(Q)|>Sm+S-2\ge Sm+2,
\]
contradicting the upper bound in \eqref{eq:critical}. For odd $m$, that inequality gives
\[
Sm\le2|E(Q)|\le Sm-2+2=Sm.
\]
All inequalities are equalities. Since $Q$ has minimum degree at least $S$, it is $S$-regular. It must also contain the deleted edge $uv$, for otherwise its degree sum would be at most $Sm-2$. Critical graphs are connected. By Brooks' theorem \cite{diestel}, the connected $S$-regular graph $Q$ with $\chi(Q)=S+1$ and $S\ge4$ must be the complete graph $K_{S+1}$.

The restriction of the original coloring to these $S+1$ vertices thus gives a pure-star avoiding coloring of $K_{S+1}-uv$ with identical colored neighborhoods at the missing-edge endpoints. We proved above that this is impossible. The mixed case follows.
\end{proof}
Theorem~\ref{thm:dup} distinguishes extending the conclusion of Cowen's theorem from extending its proof. The parity mechanism permits one deletion while requiring a genuine redistribution of colored edges rather than duplication of a critical coloring.

\section{Concluding remarks}
The three parity regimes show that the structure of edge deletion at a Ramsey threshold is governed not just by how many edges are removed, but also by how they are arranged. The optimal patterns are invariant under adjoining an arbitrary separate clique-pattern palette. Beyond optimality, the number of affected vertices controls the all-even-capacity case, the number of edges controls the positive-even-$h$ case, and a local induced deletion pattern controls the odd-$h$ case within the stated support bound.

The one-edge case brings us back to Cowen's theorem: exactly two even-leaf star targets permit a single deletion, yet the classical duplication construction cannot produce an avoiding coloring. Thus the extension of Cowen's conclusion requires a different mechanism.

\appendix
\section{Connections with other Ramsey parameters}\label{app:parameters}
The deletion problem belongs to a broader family of extremal questions. The definitions and comparisons are most transparent now that the role of deletion arrangements has been established.

\subsection{Multicolor Tur\'an numbers and restricted size Ramsey numbers}
For a tuple $\mathcal G$ define the multicolor Tur\'an number
\[
\operatorname{ex}^{(r)}(M;\mathcal G)=\max\{|E(H)|:|V(H)|=M,\ H\avoid\mathcal G\}.
\]
Then $D_M(\mathcal G)=\binom M2-\operatorname{ex}^{(r)}(M;\mathcal G)$: optimal deletion graphs at a given order are complements of the densest avoiding hosts. For the related two-color diagonal extremal and chromatic Ramsey framework, see Axenovich, Gaa and Liu \cite{axenovich}.

In contrast, the restricted size Ramsey number is
\[
\widehat r^{\,*}(\mathcal G)=\min\{|E(H)|:|V(H)|=R(\mathcal G),\ H\to\mathcal G\}.
\]
It minimizes the size of a forcing host, rather than maximizing the size of an avoiding host. When arrangement matters these questions need not give complementary thresholds. Miralaei and Shahsiah \cite{miralaei} studied this restricted size parameter for ordinary mixed star and clique targets.

\begin{corollary}\label{cor:size}
For a separate clique-pattern palette as in Theorem~\ref{thm:main}, with $N=R(\A,\B)$,
\[
\widehat r^{\,*}(\A,\B)=\begin{cases}
\displaystyle\binom N2-\binom{S+1}{2},&h=0,\\[4pt]
\displaystyle\binom N2-h/2+1,&h>0\text{ even}.
\end{cases}
\]
\end{corollary}
\begin{proof}
For $h=0$, Theorem~\ref{thm:beyond} says a forcing host has deletions supported on at most $S+1$ vertices. The largest possible deletion graph is $K_{S+1}$ together with isolates. For positive even $h$, a forcing host has fewer than $h/2$ deletions by Corollary~\ref{cor:one}, so the largest forcing deletion count is $h/2-1$. Subtract these maximum counts from $\binom N2$.
\end{proof}
For ordinary monochromatic clique targets these formulas are due to Miralaei and Shahsiah \cite[Theorem 5.5]{miralaei} and Javadi and Miralaei \cite[Theorem 1.4]{javadi}, respectively. The statements above apply also to colored-clique palettes. No general odd-$h$ restricted size formula is asserted here.

\subsection{Star-critical Ramsey numbers}
The star-critical Ramsey number $r^*(\mathcal G)$ is the least degree of a new vertex adjoined to $K_{R(\mathcal G)-1}$ that forces $\mathcal G$. Equivalently, at the Ramsey threshold it restricts deletions to edges incident with one fixed vertex. This differs from $D(\mathcal G)$, which permits arbitrary arrangements. At the one-edge threshold the notions agree:
\[
D(\mathcal G)=1\quad\Longleftrightarrow\quad r^*(\mathcal G)=R(\mathcal G)-1.
\]
Indeed, the extension by a vertex of degree $R(\mathcal G)-2$ is exactly $K_{R(\mathcal G)}-e$. For related deletion problems see \cite{buddenbook,budden1,budden2,wang}.

\begin{corollary}\label{cor:starcrit}
Let $n=R(\A)$ in the pure-star problem or $n=R(\A,\B)$ in the mixed problem. The corresponding star-critical Ramsey number is
\[
r^*=\begin{cases}n-S-1,&h=0\text{ or }h\text{ odd},\\ n-h/2,&h>0\text{ even}.\end{cases}
\]
\end{corollary}
\begin{proof}
If $d$ is the minimum number of edges incident with a single vertex whose deletion permits avoidance, monotonicity of the forcing property gives $r^*=n-d$. In the positive-even case, $d=h/2$ by Theorem~\ref{thm:main}, since every pattern of that size works. In the other two cases, a deletion star with $S+1$ edges works by the pure-star criterion on its $S+2$ vertices and, in the mixed case, the product construction. In the odd case its edge count is sufficient because $h\le S$. A deletion star with at most $S$ edges meets at most $S+1$ vertices and cannot satisfy the corresponding criterion of Theorem~\ref{thm:beyond}. The support bound in the odd mixed case holds for this star. Hence $d=S+1$.
\end{proof}
The pure-star formulas recover results of Budden and DeJonge \cite[Theorems 2.4 and 2.5]{budden2} and Luo \cite{luo}. The positive-even ordinary mixed formula also follows from the restricted size formula above; for a single tree versus complete targets see \cite[Theorems 2.2 and 2.3]{budden2}.

\section*{Tool and computational resource statement}
The author supports the Leiden Declaration on Artificial Intelligence and Mathematics. GPT-6 Sol was used for exploratory investigations on the topic of this paper. It also helped in the reorganizing of material in this revision of the manuscript.

\end{document}